\documentclass[11pt]{amsart}

\usepackage{amsmath,amssymb,amsthm,mathtools}

\usepackage{bm}

\usepackage[T1]{fontenc}
\usepackage[utf8]{inputenc}
\usepackage{float}
\usepackage{needspace}
\usepackage{tikz}
\usetikzlibrary{matrix,arrows.meta,positioning,calc,decorations.pathreplacing,shapes.geometric,shapes.misc,fit,backgrounds,patterns}
\usepackage{lmodern}
\usepackage{microtype}
\usepackage[a4paper,margin=2.7cm]{geometry}

\usepackage{enumitem}
\usepackage{booktabs}
\usepackage{graphicx}

\usepackage{xcolor}
\usepackage[
    colorlinks=true,
    linkcolor=blue,
    citecolor=blue,
    urlcolor=blue
]{hyperref}
\usepackage{theoremref}
\newtheorem{theorem}{Theorem}[section]
\newtheorem{proposition}[theorem]{Proposition}
\newtheorem{lemma}[theorem]{Lemma}
\newtheorem{corollary}[theorem]{Corollary}

\theoremstyle{definition}
\newtheorem{definition}[theorem]{Definition}
\newtheorem{example}[theorem]{Example}

\theoremstyle{remark}
\newtheorem{remark}[theorem]{Remark}

\newcommand{\R}{\mathbb{R}}

\newcommand{\Q}{\mathbb{Q}}
\newcommand{\Z}{\mathbb{Z}}
\newcommand{\N}{\mathbb{N}}

\DeclareMathOperator{\Pos}{Pos}

\newcommand{\supp}{\operatorname{supp}}

\newcommand{\interior}{\operatorname{int}}

\newcommand{\spanof}{\operatorname{span}}

\newcommand{\Nzero}{\mathbb{N}_0}
\newcommand{\DIOPH}{\mathsf{DIOPH}}
\newcommand{\TMP}{\mathsf{TMP}}
\newcommand{\PTMP}{\mathsf{PTMP}}
\newcommand{\BTMP}{\mathsf{BTMP}}
\newcommand{\Clo}{\overline{\mathcal M}}
\newcommand{\Mom}{\mathcal M}
\newcommand{\Poly}{\mathcal P}
\newcommand{\vct}{\mathbf v}
\newcommand{\et}{\mathbf e_{t^n}}
\newcommand{\Zeros}{\mathcal Z}
\newcommand{\Span}{\spanof}
\DeclareMathOperator{\cone}{cone}

\newcommand{\Int}{\interior}
\newcommand{\dd}{\mathrm d}
\newcommand{\leqm}{\leq_{\mathrm m}}
\newcommand{\eqm}{\equiv_{\mathrm m}}

\definecolor{inkblue}{RGB}{26,78,111}
\definecolor{brick}{RGB}{153,67,48}
\tikzset{axis/.style={-{Stealth[length=2mm]},thin},known/.style={inkblue,thick},escape/.style={brick,thick},every picture/.style={font=\small}}
\allowdisplaybreaks[2]
\setlist[enumerate]{leftmargin=*,itemsep=3pt,topsep=5pt}

\title[$\Sigma^0_1-$Completeness of the Truncated $\Z^d-$Moment Problem]
{$\Sigma^0_1-$Completeness of the Truncated $\Z^d-$Moment Problem}

\author{Luca Onnis}
\address{
Department of Mathematics\\ MaLGa \\
University of Genova\\
Italy
}
\email{luca.onnis@edu.unige.it}

\author{Maria Infusino}
\address{
Department of Mathematics and Computer Science\\
University of Cagliari\\
Italy
}
\email{maria.infusino@unica.it}

\date{December 7, 2026}


\hypersetup{
    pdftitle={\detokenize{Sigma^0_1-Completeness of the Truncated Z^d-Moment Problem}},
    pdfauthor={Luca Onnis and Maria Infusino}
}

\begin{document}

\begin{abstract}
For every $k\geq1$, we construct an explicit reduction from the solvability of Diophantine equations in $k$
integer unknowns to the truncated $\Z^{k+2}-$moment problem with rational data. More precisely, given a
nonzero polynomial $p$ with integer coefficients and $k$ variables, we effectively construct a rational vector with unit zeroth moment belonging to the
boundary of the $n-$truncated $\Z^{k+2}-$moment cone for any truncation order
$n\geq4\deg(p)+4$. Such a vector is $\Z^{k+2}-$representable if and only if $p$ admits an integer zero. In particular, we prove that for every $d\geq13$ and every sufficiently large fixed truncation order $n$, the $n-$truncated $\mathbb Z^d-$moment problem with rational data is complete for the recursively enumerable sets under computable many-one reductions, even with the outputs restricted to such boundary data. In every dimension $d$ and at every positive truncation order $n$, we give an algorithm in the exact real arithmetic model that decides $\Z^d$-representability for arbitrary real data except at the non-representable boundary points of the closed $n-$truncated $\Z^d-$moment cone, where it does not terminate.
\end{abstract}
\maketitle

\section{Introduction}
The truncated $\Z^d-$moment problem consists in determining whether a prescribed finite sequence of real numbers can be represented as the moment sequence of a non-negative measure supported on $\Z^d$. If such a measure exists, then we say that the measure is $\Z^d-$representing and the starting sequence is a moment sequence or a moment vector. In our previous work \cite{io2026}, we establish a finite decision algorithm for the solvability of the truncated $\Z-$moment problem for any prescribed real vector of arbitrary finite length, i.e. for any truncation order. Here we show that, for every sufficiently large but fixed dimension
$d$ and truncation order $n$, the $n-$truncated $\Z^d-$moment problem
is computationally universal. More precisely, every Turing-semidecidable
decision problem with finitely encoded inputs admits a computable
many-one reduction to the truncated $\Z^d-$moment problem with
rational data, meaning that each input can be effectively
transformed into a rational vector of prescribed moments which admits
a $\Z^d-$representing measure if and only if the answer to the
original decision problem is affirmative. Recall that a decision
problem is Turing-semidecidable if there exists a Turing machine
that halts and accepts precisely those inputs for which the answer
is affirmative.

\phantomsection
\label{sec:model}
For arbitrary real data, as in \cite{io2026}, we assume that arithmetic operations on real numbers and comparisons can be performed exactly. More precisely, we work in the Blum--Shub--Smale model over $\R$ (see \cite{bss1989}) with rational program constants, in which an algorithm may use the field operations $+,-,\times,\div$ (where defined), exact comparisons, finitely many fixed rational constants, conditional branching, and loops. The input data, however, may be arbitrary real numbers, which are supplied exactly to the algorithm. A decision algorithm must terminate with the correct answer for every admissible input. We call this the \emph{exact real arithmetic model}. Statements about recursive enumerability, computational universality and many-one reductions refer to the classical Turing model on finitely encoded inputs, as specified in Section~\ref{sec:prelim}.

Infusino, Kuna, Lebowitz and Speer \cite{ikls2017} develop a novel approach to the truncated $\Nzero-$moment problem based 
on the minimization of the moment functional over suitable families 
of non-negative polynomials on $\Nzero$, leading to an effective computable solvability 
criterion for any truncation order. Their results extend to the truncated $S-$moment problem for any
infinite discrete semi-bounded subset $S$ of $\R$. In \cite{io2026}, we extend this approach to the full integer lattice~$\Z$, obtaining an inductive solvability criterion for the truncated $\Z-$moment problem as well as a finite recursive solvability algorithm. In the multivariate setting, moment matrices, positive extensions and the geometry of the moment cone have been extensively investigated (see, for instance, \cite{curto2005,curto2008,didio2022,fialkow2010,schmudgen2017}). In particular, it is well-known that the exposed faces of the moment cone impose restrictions on the support of the representing measures (see \cite{didio2018,didio2022}); the new step here is to exploit them in an effective construction of rational moment data.

Related decidability questions arise in the study of matrix moment
sequences. De les Coves, Graf, Klingler and Netzer \cite{coves2025}
investigate whether, given a square matrix $A$ over a unital ring
$\mathcal{R}$ and a subset $\mathcal{P}\subseteq\mathcal{R}$,
$\operatorname{tr}(A^n)\in\mathcal{P}$ for all $n\in\N$,
establishing both decidability and undecidability results.
Their problem thus concerns membership of an entire matrix-generated
moment sequence in a prescribed set, rather than representability
of truncated moment data on a prescribed support.

The undecidability results established in the present work rely
instead on the connection between moment representability on
integer lattices and Diophantine solvability. The Davis--Putnam--Robinson--Matiyasevich theorem
\cite{dpr1961,mat1970} identifies the recursively enumerable
(i.e., semidecidable in the Turing sense) sets with the
Diophantine sets and implies the undecidability of Hilbert's
tenth problem. Of particular relevance to our approach are
strengthenings of this theorem that impose bounds on the
complexity of the underlying Diophantine equations.
Sun \cite{sun2021} proves undecidability of integer Diophantine
solvability with eleven unknowns, while Bayer et al.~\cite{bayeretal2025} establish
explicit universal pairs over $\Z$ with simultaneous bounds on the number of unknowns
and the degree. The construction transferring universal pairs from
$\Nzero$ to $\Z$ was formally verified by Bayer and David~\cite{bayer2025}. These simultaneous bounds are crucial to our approach, as they allow us to establish
undecidability of the $n-$truncated $\Z^d-$moment problem 
even when both the dimension $d$ and the truncation order $n$ are fixed.

The key step in establishing the computational universality of the
truncated moment problem on integer lattices is an explicit many-one
reduction from the solvability of Diophantine equations in $k$
integer unknowns to the truncated $\Z^{k+2}-$moment problem with
rational data, for every integer $k\geq1$. More precisely, given a
nonzero polynomial $p\in\Z[x_1,\ldots,x_k]$ and any truncation order
$n\geq4\deg(p)+4$, we effectively construct a rational vector
$m(p,n)$ belonging to the
boundary of the $n-$truncated $\Z^{k+2}-$moment cone, regardless of whether $p$ has an
integer zero. We prove that $m(p,n)$ admits a $\Z^{k+2}-$representing
measure if and only if $p$ has an integer zero (see
\thref{thm:construction} and \thref{thm:main}).

To establish this result, given a polynomial $p$ in $k$ variables,
we introduce an auxiliary hypersurface in $\R^{k+2}$ associated with $p$, whose sections,
obtained by fixing the first $k$ coordinates at a point $a\in\Z^k$,
are bounded in the two auxiliary coordinates if $p(a)\ne0$
and unbounded otherwise. We then construct
a finite set of lattice points on the hypersurface whose images
under the moment map form a basis for the linear span of the images
of all lattice points on the hypersurface. Crucially, this
construction does not require determining whether $p$ has an
integer zero. Starting from the average of these images, we
construct the vector $m(p,n)$ by increasing one of its
components. If $p$ has no integer zero, we use the boundedness
of the relevant coordinate to rule out the existence of a
$\Z^{k+2}-$representing measure. Conversely, if $p$ has an integer zero,
we exploit the basis property to construct a representing measure.

Combining this reduction with the explicit universal
pair in eleven integer unknowns established
in~\cite{bayeretal2025}, we obtain a universal
threshold $n_*$ with the following property.
For every fixed dimension $d\geq13$, every fixed truncation order
$n\geq n_*$ and every recursively enumerable set
$A\subseteq\Nzero$, there exists a computable map
$a\mapsto m_A(a)$ such that $m_A(a)_0=1,$ $m_A(a)\in\partial\Clo_{d,n}$ and
\[
 a\in A\quad\Longleftrightarrow\quad m_A(a)\in\Mom_{d,n},
\]
where $\Mom_{d,n}$ denotes the $n-$truncated $\Z^d-$moment cone.
Together with the recursive enumerability of rational moment
representability, this establishes the $\Sigma^0_1$-completeness
of the $n-$truncated $\Z^d-$moment problem with rational inputs under computable many-one reductions, meaning
that the problem is itself Turing-semidecidable and that every
Turing-semidecidable problem is many-one reducible to it
(see \thref{def:completeness}).
As a consequence, the problem remains undecidable even when
restricted to rational vectors lying on the boundary of the
moment cone and having zeroth component equal to one, both in
the classical Turing model and in the exact real arithmetic model
(see \thref{thm:exact-real}).
We give an explicit sufficient choice of $n_*$ in
\thref{cor:fixed} and discuss more recent preprints and their
implications for the dimension bound in \thref{rem:new}.
As a further consequence, for every $d\geq13$,
integer Diophantine solvability in $d$ variables
and the truncated $\Z^d-$moment problem with
rational inputs are recursively isomorphic
(see \thref{cor:equiv}).

The linear feasibility test \eqref{eq:representability-grid}
recognizes vectors in $\Mom_{d,n}$, while in
\thref{prop:exterior-decidability} we deal with the effective
recognition of vectors in the exterior of $\Mom_{d,n}$.
In \thref{thm:off-boundary}, we combine these two
procedures to decide in finite time the
$\Z^d-$representability of any
$m\notin\Clo_{d,n}\setminus\Mom_{d,n}$.
All steps are valid for arbitrary real inputs in our
exact real arithmetic model.

The smallest dimensions and truncation orders for universality and undecidability remain natural directions for further investigation.

In Section~\ref{sec:prelim}, we introduce the moment cones and formally define the decision problems under consideration. In Section~\ref{sec:strategy}, we present the strategy of the reduction and explain the role of the auxiliary hypersurface. In Section~\ref{sec:span}, we develop the algebraic and computational arguments required to construct the basis from lattice points, which we then use in Section~\ref{sec:reduction} to prove the main reduction. In Section~\ref{sec:undecidability}, we establish computational universality and its undecidability consequences, compare them with decidability in the univariate and semialgebraic settings, and identify the exact domain of termination of our algorithm for arbitrary real data. 

\section{Moment cones and computational framework}
\label{sec:prelim}
For $d\in\N$ and $n\in\Nzero$, let
\[
 \mathcal I_{d,n}=\{\alpha\in\Nzero^d:|\alpha|\leq n\},
 \qquad D_{d,n}=\binom{d+n}{d}.
\]
We write $\Poly_{d,n}=\R[X_1,\ldots,X_d]_{\leq n}$ and define the moment map by
\[
 z\mapsto\vct_{d,n}(z)=(z^\alpha)_{\alpha\in\mathcal I_{d,n}}
 \in\R^{D_{d,n}}.
\]
For $m\in\R^{D_{d,n}}$, we further define the associated Riesz functional by
\[
 L_m(q)=\sum_{\alpha\in\mathcal I_{d,n}}q_\alpha m_\alpha,
 \qquad q=\sum_{\alpha\in\mathcal I_{d,n}}q_\alpha X^\alpha,
\]
where $|\alpha|=\alpha_1+\cdots+\alpha_d$ and $z^\alpha=z_1^{\alpha_1}\cdots z_d^{\alpha_d}$, with the convention $z^0=1$ also for $z=0$. We denote by $\|\cdot\|$ the Euclidean norm and by $\delta_z$ the Dirac measure at $z$. For a polynomial $q\in\R[X_1,\ldots,X_d]$, we denote its real zero set by $\Zeros(q)=\{z\in\R^d:q(z)=0\}$.

\begin{definition}[$n-$truncated $\Z^d-$moment cone]
\thlabel{def:cone}
For $n\geq1$, the $n-$truncated $\Z^d-$moment cone
$\Mom_{d,n}$ is the set of all vectors
$m\in\R^{D_{d,n}}$ for which there exists a non-negative
measure $\mu$ on $\Z^d$ such that
\[
 m_\alpha=\int_{\Z^d}z^\alpha\,\dd\mu(z),
 \qquad \forall\alpha\in\mathcal I_{d,n}.
\]
Such a vector is called \emph{$\Z^d-$representable}, or an
$n-$truncated $\Z^d-$moment vector, and $\mu$ is called
a \emph{$\Z^d-$representing measure} for $m$.
We denote by $\Clo_{d,n}$ the Euclidean closure of $\Mom_{d,n}$.
\end{definition}
By Richter's theorem \cite{richter1957,schmudgen2017,didio2022}, we have
\begin{equation}\label{eq:atomic}
 \Mom_{d,n}=\cone\{\vct_{d,n}(z):z\in\Z^d\},
\end{equation}
where, for a subset $A$ of a real vector space, $\cone(A)$ denotes the set of all finite non-negative linear combinations of elements of $A$. Moreover, every $\Z^d-$representable vector admits a $\Z^d-$representing measure supported on at most $D_{d,n}$ points.

\begin{definition}[Non-negative polynomials]\thlabel{def:pos}
We denote by
\[
 \Pos(\Z^d)=\{q\in\R[X_1,\ldots,X_d]:q(z)\geq0\text{ for all }z\in\Z^d\}
\]
the cone of polynomials non-negative on $\Z^d$, and set $\Pos_n(\Z^d)=\Pos(\Z^d)\cap\Poly_{d,n}$.
\end{definition}

For any $S\subseteq\R^d$, we further denote by $I(S)$ the ideal of polynomials in $\R[X_1,\ldots,X_d]$ vanishing on $S$. By identifying each $q\in\Poly_{d,n}$ with its coefficient vector in $\R^{D_{d,n}}$, we have
\[
 \langle q,\vct_{d,n}(z)\rangle=L_{\vct_{d,n}(z)}(q)=q(z).
\]
Thus, $q$ is orthogonal to the linear span of $\{\vct_{d,n}(z):z\in S\}$ if and only if $q$ vanishes on $S$, which gives the identity
\begin{equation}\label{eq:vanishing-span}
 \big(\Span_{\R}\{\vct_{d,n}(z):z\in S\}\big)^\perp
 = I(S)\cap\Poly_{d,n}.
\end{equation}

\begin{remark}[Full dimensionality]\thlabel{rem:dimension}
The lattice $\Z^d$ is Zariski dense in $\R^d$, meaning that the only polynomial vanishing at every point of $\Z^d$ is the zero polynomial. Indeed, the assertion for $d=1$ follows from the fact that a nonzero univariate polynomial has finitely many roots, while the general case follows by applying this argument to one variable at a time. Consequently, by \eqref{eq:vanishing-span} we have
\[
 \Span_{\R}\{\vct_{d,n}(z):z\in\Z^d\}=\R^{D_{d,n}}.
\]
Since each $\vct_{d,n}(z)$, with $z\in\Z^d$, belongs to $\Mom_{d,n}$ by \eqref{eq:atomic}, the cone $\Mom_{d,n}$ is full dimensional.
\end{remark}

\begin{remark}[Non-negativity and exposed faces]\thlabel{rem:positivity}
By \eqref{eq:atomic}, $L_m(q)\geq0$ for every $m\in\Mom_{d,n}$ if and only if $q\in\Pos_n(\Z^d)$. Hence, $\Pos_n(\Z^d)$ is the dual cone of $\Mom_{d,n}$ under the pairing $(m,q)\mapsto L_m(q)$, and as a consequence (see, e.g., \cite{rockafellar1970}), we have
\[
 \Clo_{d,n}=\{m\in\R^{D_{d,n}}:L_m(q)\geq0\text{ for all }q\in\Pos_n(\Z^d)\}.
\]
Since $\Mom_{d,n}$ is a full-dimensional convex cone,
it has the same interior as its closure (see, e.g.,
\cite[Theorem~6.3]{rockafellar1970}) and, hence, we have
\[
\partial\Mom_{d,n}=\partial\Clo_{d,n}.
\]
By the supporting hyperplane theorem for closed
convex cones, we obtain, for every $m\in\Clo_{d,n}$,
the equivalence
\begin{equation}\label{eq:face}
 m\in\partial\Clo_{d,n}
 \quad\Longleftrightarrow\quad
 \exists q\in\Pos_n(\Z^d)\setminus\{0\}: L_m(q)=0.
\end{equation}
In particular, if $L_m(q)=0$ for a polynomial $q\in\Pos_n(\Z^d)\setminus\{0\}$ and $m$ admits a $\Z^d-$representing measure $\mu$, then
\[
 0=L_m(q)=\int_{\Z^d}q(z)\,\dd\mu(z)
 \quad\Longrightarrow\quad \supp\mu\subseteq\Zeros(q)\cap\Z^d.
\]
Thus, an exposed face of the closed moment cone imposes a polynomial equation on the support of every representing measure.
\end{remark}

\begin{example}\thlabel{ex:ray}
For any $a>0$, the vector $m=(1,0,0,0,a)$ belongs to $\partial\Clo_{1,4}$ but is not $\Z-$representable. Indeed, for integers $N$ with $N^4\geq a$, the probability measures
\[
 \mu_N=\left(1-\frac{a}{N^4}\right)\delta_0+
 \frac{a}{2N^4}(\delta_{-N}+\delta_N)
\]
have moment vectors $(1,0,a/N^2,0,a)$, which converge to $m$. Since $L_m(X^2)=0$ and $X^2\in\Pos_4(\Z)\setminus\{0\}$, \eqref{eq:face} ensures that $m$ lies on the boundary of the closed cone $\Clo_{1,4}$. However, any $\Z-$representing measure for $m$ would have mass one and zero second moment and would, therefore, be equal to $\delta_0$, contradicting the prescribed fourth moment $a>0$.
\end{example}

The distinction between membership in $\Clo_{d,n}$ and membership in $\Mom_{d,n}$ illustrated by this example is central to our reduction: we will construct boundary vectors of the closed moment cone whose actual representability encodes Diophantine solvability.

\begin{definition}[Decision problems]\thlabel{def:problems}
For $d\in\N$, we consider the following problems:
\begin{enumerate}[label=\textup{(\roman*)}]
 \item $\DIOPH_d$ (integer Diophantine solvability): given $p\in\Z[X_1,\ldots,X_d]$, determine whether $\Zeros(p)\cap\Z^d\ne\emptyset$.
 \item $\TMP_d$ (truncated moment problem):
 given an integer $n\geq1$ and
 $m\in\R^{D_{d,n}}$, determine whether
 $m\in\Mom_{d,n}$.

 \item $\BTMP_d$ (boundary truncated moment problem):
 the restriction of $\TMP_d$ to vectors
 $m\in\partial\Clo_{d,n}$ with $m_0=1$.
 \item $\PTMP_d$ (polynomially specified partial moment problem): given $p\in\Z[X_1,\ldots,X_d]$, determine whether there exists a probability measure $\mu$ on $\Z^d$ such that $\int_{\Z^d}p^2\,\dd\mu=0$.
\end{enumerate}
We denote their restrictions to
rational data by $\TMP_d(\Q)$ and $\BTMP_d(\Q)$,
respectively. A superscript $(n)$ indicates that
the truncation order is fixed.
\end{definition}

The problems $\TMP_d$ and $\BTMP_d$ are studied
in the \hyperref[sec:model]{exact real arithmetic model}.
Their rational restrictions, as well as $\DIOPH_d$
and $\PTMP_d$, can also be studied in the classical
Turing model (see \cite{turing1937}). We use finite binary encodings: integers in signed binary, rationals as reduced fractions with positive denominators, polynomials as lists of monomials and coefficients, and moment vectors as lists of coordinates in a fixed computable order, including the dimension and truncation order when they are part of the input.

On rational inputs, every quantity computed in our exact real arithmetic model remains rational, since the program constants are rational and field operations preserve rationality. The entire computation can therefore be simulated exactly by a Turing machine. Consequently, undecidability of a rational restriction in the Turing model implies undecidability of that restriction and, hence, of the unrestricted real-input problem, in our model. This simulation does not address BSS machines with arbitrary real program constants.

Let us recall some standard notions from computability theory (see e.g. \cite{rogers1987,cooper2004}).

\begin{definition}[Semidecidability and recursive enumerability]\thlabel{def:semidecidability}
A set is \emph{semidecidable} in our exact real arithmetic model if there is an algorithm which halts and accepts precisely on its elements, but need not terminate on other inputs. For finitely encoded inputs, a set is \emph{recursively enumerable}, or \emph{semidecidable in the classical Turing model}, if the analogous property holds for a Turing machine. A decision problem is recursively enumerable when its set of affirmative instances is recursively enumerable.
\end{definition}

\begin{definition}[Many-one reduction and recursive isomorphism]
\thlabel{def:manyone}
For decision problems $A$ and $B$ with finite encodings, we write $A\leqm B$ if there is a total computable map between encodings that sends every admissible instance of $A$ to an admissible instance of $B$ with the same answer. Here total computability means that the algorithm implementing the map halts on every finite input in the classical Turing model. If $A\leqm B$ and $B\leqm A$, we write $A\eqm B$.
Two ordinary decision problems $A$ and $B$ are said
to be \emph{recursively isomorphic} if there exists
a computable bijection between their respective
sets of instances preserving affirmative and negative
answers. Since the inverse of a computable bijection
is itself computable, recursive isomorphism implies
many-one equivalence. The converse does not hold
in general.
\end{definition}

\begin{definition}[Computational universality and $\Sigma^0_1$-completeness]\thlabel{def:completeness}
An ordinary decision problem $B$ with finite encodings is \emph{$\Sigma^0_1$-complete} if it is recursively enumerable and $A\leqm B$ for every recursively enumerable set $A\subseteq\Nzero$. We use the term \emph{computational universality} to describe the ability to encode every semidecidable decision problem by a computable many-one reduction.
\end{definition}

If $A\leqm B$, the undecidability of $A$ in the classical Turing model implies that of $B$.
In the case of $\BTMP_d(\Q)$, a decision algorithm is only
required to terminate and return the correct answer for rational
input vectors of unit mass belonging to the boundary of the
closed moment cone. Thus, any reduction to $\BTMP_d(\Q)$
must produce vectors satisfying these conditions,
regardless of whether the original instance is affirmative
or negative.

\section{The Diophantine reduction: geometric strategy}
\label{sec:strategy}
The existence of an integer zero of a polynomial $p\in\Z[x_1,\ldots,x_k]$ is equivalent to the existence of a probability measure $\mu$ on $\Z^k$ satisfying
\[
 \int_{\Z^k} p^2\,\dd\mu=0.
\]
Indeed, an integer zero yields such a measure by taking the corresponding Dirac measure, and conversely, any such measure must be concentrated on $\Zeros(p)\cap\Z^k$. Thus, $\PTMP_k\eqm\DIOPH_k$ via the identity on the input polynomial. For the truncated moment problem, however, this single polynomial constraint is not sufficient. Our goal is to construct, from $p$ and a sufficiently large truncation order $n$, a vector $m(p,n)\in\Q^{D_{k+2,n}}$ such that
\begin{equation}\label{eq:reduction-goal}
 \exists x^*\in\Z^k:\ p(x^*)=0
 \quad\Longleftrightarrow\quad
 m(p,n)\in\Mom_{k+2,n}.
\end{equation}
All its coordinates must be computed without knowing whether $p$ has an integer zero. To this end, we first introduce an auxiliary hypersurface whose lattice points distinguish the two cases through the boundedness of one of their coordinates.

\subsection{Geometry of the auxiliary hypersurface}
Let us fix $k\geq1$ and $p\in\Z[x_1,\ldots,x_k]\setminus\{0\}$. We write $z=(x,t,s)\in\R^{k+2}$ and, for $M>0$, we introduce the polynomial
\begin{equation}\label{eq:R}
 r_{M,p}(x,t,s)=t^2p(x)^2+s^2-M^2.
\end{equation}
We consider its real zero set $\Zeros(r_{M,p})=\{z\in\R^{k+2}:r_{M,p}(z)=0\}$ and the linear space generated by its image under the moment map,
\[
 V_{M,n}=\Span_{\R}\{\vct_{k+2,n}(z):z\in\Zeros(r_{M,p})\}
 \subseteq\R^{D_{k+2,n}}.
\]
For each $a\in\R^k$, we define the fiber of $\Zeros(r_{M,p})$ over $a$ as the set of all points of the hypersurface whose first $k$ coordinates are equal to $a$, namely
\[
 \Zeros(r_{M,p})\cap(\{a\}\times\R^2)
 =\{(a,t,s)\in\R^{k+2}:t^2p(a)^2+s^2=M^2\}.
\]
By identifying $(a,t,s)$ with $(t,s)$ for fixed $a$, we can regard this fiber as a subset of the $(t,s)$-plane.

\begin{figure}[htbp]
\centering
\begin{tikzpicture}[x=.43cm,y=.28cm, scale = 0.75]
 \begin{scope}
  \draw[axis] (-6,0)--(6,0) node[right] {$t$};
  \draw[axis] (0,-6)--(0,6.1) node[above] {$s$};
  \draw[gray,densely dashed] (-2.5,-5.7)--(-2.5,5.7) (2.5,-5.7)--(2.5,5.7);
  \draw[known] (0,0) ellipse[x radius=2.5,y radius=5];
  \foreach \x/\y in {0/5,0/-5,2/3,-2/3,2/-3,-2/-3}{\fill[inkblue] (\x,\y) circle[radius=1.8pt];}
  \node[anchor=west] at (.25,5.1) {$5$};
  \node[anchor=west] at (.25,-5.1) {$-5$};
  \node[below] at (0,-7) {\shortstack{$p(a)=2$\\$4t^2+s^2=25$\\$|t|\leq 5/2$}};
 \end{scope}
 \begin{scope}[xshift=6.9cm]
  \draw[axis] (-6,0)--(6,0) node[right] {$t$};
  \draw[axis] (0,-6)--(0,6.1) node[above] {$s$};
  \foreach \y in {-5,5}{
   \draw[known,{Stealth[length=2mm]}-{Stealth[length=2mm]}] (-6,\y)--(6,\y);
   \foreach \x in {-5,...,5}{\fill[inkblue] (\x,\y) circle[radius=1.65pt];}
  }
  \node[above right] at (0,5) {$5$};
  \node[below right] at (0,-5) {$-5$};
  \node[below] at (0,-7) {\shortstack{$p(a)=0$\\$s=\pm5$\\$t\in\R$}};
 \end{scope}
\end{tikzpicture}
\caption{Real fibers of $\Zeros(r_{5,p})$ over a fixed $a\in\Z^k$. The dots mark integer pairs $(t,s)$ on the depicted curves. On the left, there are only finitely many such pairs; on the right, the entire integer lines $(N,\pm5)$, $N\in\Z$, are allowed.}
\label{fig:fibers}
\end{figure}
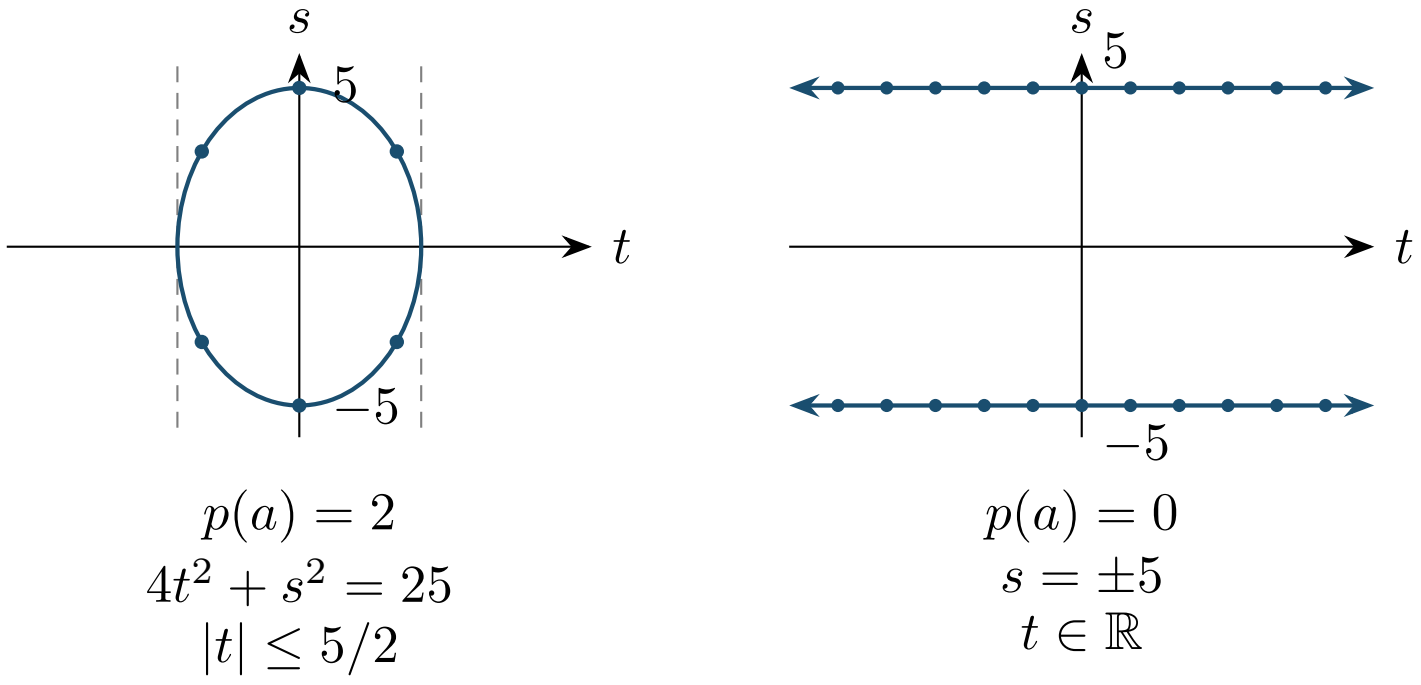

\begin{proposition}[Bounded and unbounded fibers]\thlabel{prop:fibers}
Let $M>0$ and $a\in\R^k$. Under the above identification, the fiber of $\Zeros(r_{M,p})$ over $a$ is
\begin{enumerate}[label=\textup{(\roman*)}]
 \item an ellipse with semiaxes $M/|p(a)|$ and $M$ if $p(a)\ne0$;
 \item the two lines $s=\pm M$, with no restriction on $t$, if $p(a)=0$.
\end{enumerate}
In particular, for every positive integer $M$, we have
\begin{equation}\label{eq:unbounded-fiber}
 \exists a\in\Z^k:p(a)=0
 \quad\Longleftrightarrow\quad
 \{|t|:(x,t,s)\in\Zeros(r_{M,p})\cap\Z^{k+2}\}\text{ is unbounded}.
\end{equation}
If $p$ has no integer zero, then $|t|\leq M$ at every lattice point of $\Zeros(r_{M,p})$.
\end{proposition}
\begin{proof}
The fiber over $a$ is given by $p(a)^2t^2+s^2=M^2$, which immediately yields (i) and (ii). If $a\in\Z^k$ and $p(a)\ne0$, then $|p(a)|\geq1$ and so $|t|\leq M/|p(a)|\leq M$. Hence, if $p$ has no integer zero, the $t$-coordinates of all lattice points of the hypersurface are bounded by $M$. Conversely, if $p(a)=0$ for some $a\in\Z^k$ and $M$ is a positive integer, then $(a,N,M)\in\Zeros(r_{M,p})\cap\Z^{k+2}$ for every $N\in\Z$, which proves \eqref{eq:unbounded-fiber}.
\end{proof}
Figure~\ref{fig:fibers} illustrates the two types of fibers.
For a positive integer $M$ and any integer $n\geq\deg(r_{M,p}^2)$, the constraint $L_m(r_{M,p}^2)=0$ forces every $\Z^{k+2}-$representing measure for $m$ to be supported on $\Zeros(r_{M,p})\cap\Z^{k+2}$ (see \thref{rem:positivity}). If, in addition, $m_0=1$ and $L_m(t^n)>M^n$, then representability of $m$ requires the existence of an integer zero of $p$. Indeed, otherwise \thref{prop:fibers} would imply $|t|\leq M$ on the support of any representing measure $\mu$, yielding
\[
 L_m(t^n)=\int_{\Z^{k+2}} t^n\,\dd\mu\leq M^n m_0=M^n,
\]
a contradiction. The difficulty is to construct a rational vector $m$ satisfying these constraints and ensuring the converse implication, without knowing whether $p$ has an integer zero.

To this end, we need to construct a positive integer $M$ and a finite set of points $z_i=(a_i,t_i,s_i)$ in $\Zeros(r_{M,p})\cap\Z^{k+2}$, with $p(a_i)\ne0$, whose images under the moment map form a basis of $V_{M,n}$. In Section~\ref{sec:reduction}, this basis will be used to construct a representing measure when $p$ has an integer zero. We first construct a basis of $V_{1,n}$ from the images of rational points on $\Zeros(r_{1,p})$ and then suitably rescale their last two coordinates to obtain the required lattice points.

\subsection{Strategy of the construction}
Let us explain the role of the basis before carrying out its construction. For $z=(x,t,s)\in\R^{k+2}$, we write the multi-indices in $\mathcal I_{k+2,n}$ as triples $(\alpha,\beta,\gamma)$, where $\alpha\in\Nzero^k$, $\beta,\gamma\in\Nzero$, and $|\alpha|+\beta+\gamma\leq n$. The corresponding monomials are $x^\alpha t^\beta s^\gamma$. We denote by $\et\in\R^{D_{k+2,n}}$ the vector defined by
\[
 (\et)_{(\alpha,\beta,\gamma)}=\begin{cases}
 1,&\alpha=0,\ \beta=n,\ \gamma=0,\\
 0,&\text{otherwise}.
 \end{cases}
\]
Thus, for every $q\in\Poly_{k+2,n}$, the value $L_{\et}(q)$ is the coefficient of the monomial $t^n$ in $q$.

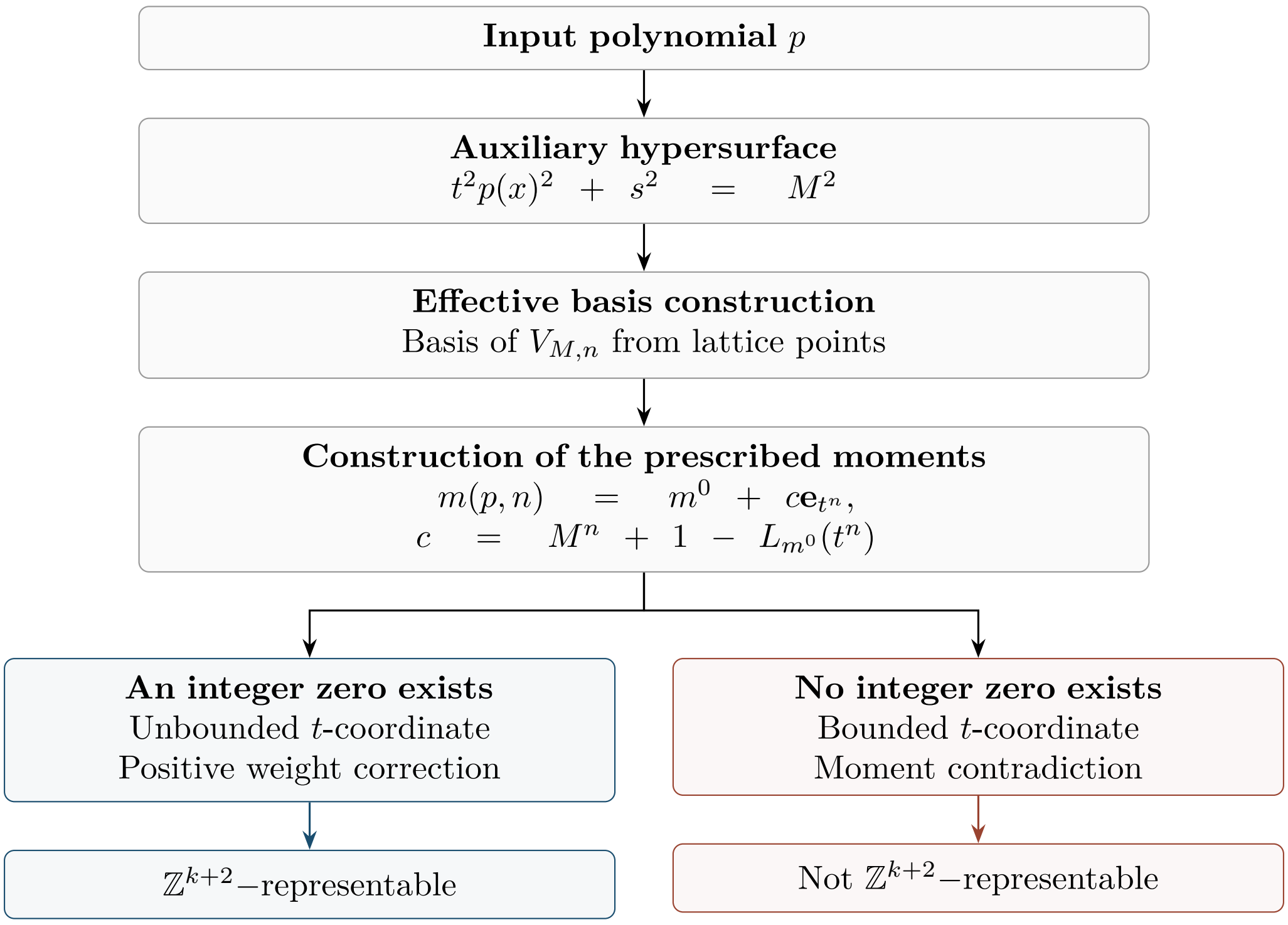
\begin{figure}[!htbp]
\centering
\begin{tikzpicture}[
  node distance=5mm and 7mm,
  >={Stealth[length=2.2mm]},
  box/.style={draw=black!40, rounded corners=3pt, align=center, fill=gray!4, inner sep=5pt, font=\small, scale = 1},
  central/.style={box,text width=.66\textwidth},
  goodbox/.style={box, draw=inkblue, fill=inkblue!4,text width=.39\textwidth},
  badbox/.style={box, draw=brick, fill=brick!4,text width=.39\textwidth},
  arr/.style={-Stealth, semithick}
]
\node[central] (top) {\textbf{Input polynomial} $p$};
\node[central,below=of top] (hyp) {\textbf{Auxiliary hypersurface}\\$t^2p(x)^2+s^2=M^2$};
\node[central,below=of hyp] (basis) {\textbf{Effective basis construction}\\
Basis of $V_{M,n}$ from lattice points};
\node[central,below=of basis] (data) {\textbf{Construction of the prescribed moments}\\$m(p,n)=m^0+c\et$,\\$c=M^n+1-L_{m^0}(t^n)$};
\node[goodbox,anchor=north east] (yes) at ([xshift=-3mm,yshift=-9mm]data.south)
 {\textbf{An integer zero exists}\\Unbounded $t$-coordinate\\Positive weight correction};
\node[badbox,anchor=north west] (no) at ([xshift=3mm,yshift=-9mm]data.south)
 {\textbf{No integer zero exists}\\Bounded $t$-coordinate\\Moment contradiction};
\node[goodbox,below=of yes] (repr) {$\Z^{k+2}-$representable};
\node[badbox,below=of no] (nonrepr) {Not $\Z^{k+2}-$representable};
\draw[arr] (top)--(hyp);
\draw[arr] (hyp)--(basis);
\draw[arr] (basis)--(data);
\draw[arr] (data.south)--++(0,-4mm)-|(yes.north);
\draw[arr] (data.south)--++(0,-4mm)-|(no.north);
\draw[arr,inkblue] (yes)--(repr);
\draw[arr,brick] (no)--(nonrepr);
\end{tikzpicture}
\caption{Proof strategy for nonconstant $p$ and any integer $n\geq4\deg(p)+4$. The same rational data are constructed without determining whether $p$ admits an integer zero. The two cases differ in the boundedness of the $t$-coordinate and, hence, in the representability of the constructed data.}
\label{fig:reduction-summary}
\end{figure}

For a nonconstant polynomial $p$ and an integer $n\geq4\deg(p)+4$, we will first construct the required lattice points and take the average $m^0$ of their images under the moment map. We then define $m(p,n)=m^0+c\et$, where $c=M^n+1-L_{m^0}(t^n)$. Since each selected point satisfies $p(a_i)\ne0$, we have $|t_i|\leq M$ and, hence, $L_{m^0}(t^n)\leq M^n$. Thus, $c\geq1$, and by linearity, $L_{m(p,n)}(t^n)=M^n+1>M^n$. The values of the Riesz functional on all other monomials of degree at most $n$ remain unchanged. In particular, since the degree of $r_{M,p}^2$ in $t$ is four and $n\geq8$, we have $L_{m(p,n)}(r_{M,p}^2)=L_{m^0}(r_{M,p}^2)=0$. If an integer zero $x^*$ of $p$ exists, the images of the points $(x^*,N,M)$ under the moment map, normalized by $N^n$, converge to $\et$. The basis of $V_{M,n}$ then allows us to correct the small difference between $\et$ and these normalized images by adjusting the weights of the original points, while keeping them positive. If no such zero exists, the bound $|t|\leq M$ excludes representability. Figure~\ref{fig:reduction-summary} illustrates this strategy. Constant polynomials, including the zero polynomial, are treated separately in Section~\ref{sec:reduction}.

\section{Effective basis construction on the auxiliary hypersurface}
\label{sec:span}
We now carry out the basis construction required in Section~\ref{sec:strategy}. Throughout this section, $k$ and the nonzero polynomial $p$ are as in that section.

\subsection{Polynomial vanishing on a finite rational grid}
Let us assume that $n\geq2\deg(p)+2=\deg(r_{1,p})$. For every $a\in\R^k$ with $p(a)\ne0$, we parametrize the fiber of $\Zeros(r_{1,p})$ over $a$ by the map
\begin{equation}\label{eq:phi}
 \Phi(a,u)=\left(a,\frac{2u}{p(a)(1+u^2)},\frac{1-u^2}{1+u^2}\right),
 \qquad u\in\R.
\end{equation}
By direct substitution, $r_{1,p}(\Phi(a,u))=0$ for every $u\in\R$. Conversely, if $(a,t,s)\in\Zeros(r_{1,p})$ with $s\ne-1$, the identity $p(a)^2t^2+s^2=1$ gives $\Phi(a,u)=(a,t,s)$ for $u=p(a)t/(1+s)$. The remaining point of the fiber, $(a,0,-1)$, is the limit of $\Phi(a,u)$ as $|u|\to\infty$. Since the fiber is closed, we conclude that
\begin{equation}\label{eq:phi-density}
 \overline{\{\Phi(a,u):u\in\R\}}
 =\{(a,t,s)\in\R^{k+2}:r_{1,p}(a,t,s)=0\}.
\end{equation}
Moreover, whenever $a\in\Z^k$ with $p(a)\ne0$ and $u\in\Q$, we have $\Phi(a,u)\in\Q^{k+2}$. We now select a finite set of rational points on $\Zeros(r_{1,p})$ by defining
\begin{equation}\label{eq:grid}
 G_{p,n}=\left\{\Phi(a,u):\begin{array}{l}
 a\in\{0,\ldots,n(\deg(p)+1)+\deg(p)\}^k,\ p(a)\ne0,\\
 u\in\{0,\ldots,2n\}
 \end{array}\right\}.
\end{equation}
By construction, $G_{p,n}\subseteq\Zeros(r_{1,p})\cap\Q^{k+2}$. The purpose of this choice is to ensure that the images of the points in $G_{p,n}$ under the moment map span $V_{1,n}$ (see \thref{cor:rational-basis}). In view of \eqref{eq:vanishing-span}, it is sufficient to prove that a polynomial of degree at most $n$ vanishes on $G_{p,n}$ if and only if it vanishes on the whole hypersurface. The following lemma establishes this equivalence and characterizes these polynomials explicitly.

\begin{lemma}[Vanishing on a finite rational grid]\thlabel{lem:vanishing-grid}
Let $p\in\Z[x_1,\ldots,x_k]\setminus\{0\}$, and let $n\geq2\deg(p)+2$. For the set $G_{p,n}$ defined in \eqref{eq:grid}, we have
\begin{equation}\label{eq:ideals}
 I(G_{p,n})\cap\Poly_{k+2,n}
 =I(\Zeros(r_{1,p}))\cap\Poly_{k+2,n}
 =\{r_{1,p}h:h\in\Poly_{k+2,n-2\deg(p)-2}\}.
\end{equation}
\end{lemma}
\begin{proof}
Since $\deg(r_{1,p})=2\deg(p)+2$ and $G_{p,n}\subseteq\Zeros(r_{1,p})$, we have
\[
 \{r_{1,p}h:h\in\Poly_{k+2,n-2\deg(p)-2}\}
 \subseteq I(\Zeros(r_{1,p}))\cap\Poly_{k+2,n}
 \subseteq I(G_{p,n})\cap\Poly_{k+2,n}.
\]
It remains to show that any $q\in I(G_{p,n})\cap\Poly_{k+2,n}$ is divisible by $r_{1,p}$. We first extend the vanishing of $q$ to all the fibers over points $a\in\R^k$ with $p(a)\ne0$, and then establish the required divisibility by polynomial division.

\emph{Step 1: Vanishing on the fibers over $p(a)\ne0$.} Let us write
\[
 q(x,t,s)=\sum_{|\alpha|+\beta+\gamma\leq n}q_{\alpha,\beta,\gamma}x^\alpha t^\beta s^\gamma,
\]
where $\alpha\in\Nzero^k$ and $\beta,\gamma\in\Nzero$. For $p(x)\ne0$ we further set
\[
 h_q(x,u)=p(x)^{n+1}(1+u^2)^n q(\Phi(x,u)).
\]
The factor $p(x)^n(1+u^2)^n$ clears the denominators, while the additional factor $p(x)$ ensures that the resulting polynomial vanishes also at the grid nodes with $p(a)=0$, which are excluded from the parametrization. Substituting \eqref{eq:phi}, we obtain
\begin{align*}
 h_q(x,u)=\sum_{|\alpha|+\beta+\gamma\leq n}q_{\alpha,\beta,\gamma}
 &x^\alpha p(x)^{n+1-\beta}(2u)^\beta(1-u^2)^\gamma(1+u^2)^{n-\beta-\gamma}.
\end{align*}
Since $n+1-\beta\geq1$ and $n-\beta-\gamma\geq0$, the expression on the right defines a polynomial in $(x,u)$ on all of $\R^{k+1}$, and every summand is divisible by $p(x)$. The total degree in the variables $x$ of each summand is at most
\[
 |\alpha|+\deg(p)(n+1-\beta)\leq n+\deg(p)(n+1)=n(\deg(p)+1)+\deg(p),
\]
while its degree in $u$ is at most
\[
 \beta+2\gamma+2(n-\beta-\gamma)=2n-\beta\leq2n.
\]
Consequently, $\deg_x(h_q)\leq n(\deg(p)+1)+\deg(p)$ and $\deg_u(h_q)\leq2n$. Let us now consider the grid
\[
 \{0,\ldots,n(\deg(p)+1)+\deg(p)\}^k\times\{0,\ldots,2n\}.
\]
For every point $(a,u)$ of this grid with $p(a)\ne0$, the definition of $G_{p,n}$ gives $q(\Phi(a,u))=0$, so $h_q(a,u)=0$. If $p(a)=0$, then $h_q(a,u)=0$ since $h_q$ is divisible by $p(x)$. Thus, $h_q$ vanishes on the whole Cartesian grid. In each variable the number of grid values exceeds the corresponding degree bound. Applying the univariate root bound successively to each of the $k+1$ variables, we conclude that $h_q\equiv0$.

In particular, for every $a\in\R^k$ with $p(a)\ne0$, since $p(a)^{n+1}(1+u^2)^n\ne0$ for every $u\in\R$, we have $q(\Phi(a,u))=0$ for all $u\in\R$. By continuity of $q$ and \eqref{eq:phi-density}, $q$ vanishes on the entire real fiber over every such $a$.

\emph{Step 2: Divisibility by $r_{1,p}$.} Since $r_{1,p}=s^2+p(x)^2t^2-1$ is monic of degree two in $s$, division in the polynomial ring $\R[x_1,\ldots,x_k,t][s]$ gives the unique decomposition
\begin{equation}\label{eq:div}
 q=r_{1,p}h+f(x,t)s+g(x,t),
\end{equation}
where $h\in\R[x_1,\ldots,x_k,t,s]$ and $f,g\in\R[x_1,\ldots,x_k,t]$. Fix any $a\in\R^k$ with $p(a)\ne0$. For any $|t|<1/|p(a)|$, let $\rho=\sqrt{1-p(a)^2t^2}>0$. The two points $(a,t,\pm \rho)$ belong to the fiber over $a$, since
\[
 r_{1,p}(a,t,\pm \rho)
 =p(a)^2t^2+\rho^2-1
 =p(a)^2t^2+1-p(a)^2t^2-1=0.
\]
Evaluating \eqref{eq:div} at these points and using Step~1, we obtain
\[
 f(a,t)\rho+g(a,t)=0,\qquad -f(a,t)\rho+g(a,t)=0.
\]
Adding and subtracting these equalities yields $f(a,t)=g(a,t)=0$. Since both are polynomials in $t$ and vanish on a nonempty interval, they vanish for every $t\in\R$. Since $p$ is a nonzero polynomial, the set $\{a\in\R^k:p(a)\ne0\}$ is dense in $\R^k$. For every fixed $t\in\R$, the polynomials $f(\cdot,t)$ and $g(\cdot,t)$ vanish on this dense set and, by continuity, vanish on all of $\R^k$. As $t\in\R$ was arbitrary, we conclude that $f=g=0$. It follows from \eqref{eq:div} that $q=r_{1,p}h$. If $q\ne0$, additivity of total degree under multiplication gives $\deg(h)=\deg(q)-(2\deg(p)+2)\leq n-2\deg(p)-2$; if $q=0$, we take $h=0$. This establishes the remaining inclusion in \eqref{eq:ideals}.
\end{proof}

\subsection{Effective construction of a basis}
The preceding lemma identifies the orthogonal complement of $V_{1,n}$ through \eqref{eq:vanishing-span}. We can therefore determine the dimension of $V_{1,n}$ and construct a basis by applying Gaussian elimination to the images of the points in $G_{p,n}$ under the moment map.

\begin{corollary}[Dimension and basis of $V_{1,n}$]\thlabel{cor:rational-basis}
Let $p\in\Z[x_1,\ldots,x_k]\setminus\{0\}$, and let $n\geq2\deg(p)+2$. Then
\[
 \Span_{\R}\{\vct_{k+2,n}(z):z\in G_{p,n}\}=V_{1,n},
\]
and
\begin{equation}\label{eq:ell}
 \begin{aligned}
 \ell=\dim V_{1,n}&=D_{k+2,n}-D_{k+2,n-2\deg(p)-2}=\binom{k+2+n}{k+2}-\binom{k+n-2\deg(p)}{k+2}.
 \end{aligned}
\end{equation}
Moreover, there is a finite algorithm using only integer and rational arithmetic that selects points $\widehat z_1,\ldots,\widehat z_\ell$ in $G_{p,n}$ whose images under the moment map form a basis of $V_{1,n}$.
\end{corollary}
\begin{proof}
By \eqref{eq:vanishing-span} and \thref{lem:vanishing-grid} we have
\begin{align*}
 \big(\Span_{\R}\{\vct_{k+2,n}(z):z\in G_{p,n}\}\big)^\perp
 &=I(G_{p,n})\cap\Poly_{k+2,n}=I(\Zeros(r_{1,p}))\cap\Poly_{k+2,n}=V_{1,n}^\perp.
\end{align*}
Since both linear spaces are finite-dimensional, equality of their orthogonal complements gives the claimed equality of the spaces. Moreover, by \eqref{eq:ideals}, the linear map
\[
 T:\Poly_{k+2,n-2\deg(p)-2}\longrightarrow V_{1,n}^\perp,\qquad h\longmapsto r_{1,p}h,
\]
is surjective. It is also injective since $r_{1,p}\not\equiv0$ and the polynomial ring has no zero divisors. Hence, $\dim V_{1,n}^\perp=\dim\Poly_{k+2,n-2\deg(p)-2}=D_{k+2,n-2\deg(p)-2}$, and subtracting this dimension from $D_{k+2,n}$ yields \eqref{eq:ell}.

To construct a basis, we enumerate the finite grid in \eqref{eq:grid}, evaluate $p$ at its integer points $a$, discard those with $p(a)=0$, and compute the remaining points $\Phi(a,u)$ using \eqref{eq:phi}. We then form the matrix $A$ whose columns are $\vct_{k+2,n}(z)$ for $z\in G_{p,n}$. Its entries are rational, and its rank is $\ell$ since $\operatorname{Im}(A)=V_{1,n}$. By applying Gaussian elimination over $\Q$ to $A$, we identify the indices of its $\ell$ pivot columns. The corresponding columns of the original matrix $A$ form a basis of $V_{1,n}$. Counting the pairs $(a,u)$ in \eqref{eq:grid} before excluding those with $p(a)=0$ shows that at most $(n(\deg(p)+1)+\deg(p)+1)^k(2n+1)$ candidate points are needed, independently of the coefficients of $p$.
\end{proof}

The points selected in \thref{cor:rational-basis} have integer first $k$ coordinates and rational last two coordinates. The next proposition shows that we can make these last two coordinates integers by a common rescaling, while obtaining a basis of $V_{M,n}$ for the corresponding positive integer $M$.

\begin{proposition}[Effective basis construction from lattice points]\thlabel{prop:span}
For every $p\in\Z[x_1,\ldots,x_k]\setminus\{0\}$ and every integer $n\geq2\deg(p)+2$, there is a finite algorithm using only integer and rational arithmetic that constructs a positive integer $M$ and a set $\{z_1,\ldots,z_\ell\}$ of points in $\Zeros(r_{M,p})\cap\Z^{k+2}$, where $\ell$ is given by \eqref{eq:ell}, such that
\begin{equation}\label{eq:basis}
 \{\vct_{k+2,n}(z_i):1\leq i\leq\ell\}
 \text{ is a basis of } V_{M,n}.
\end{equation}
Moreover, all $z_i=(a_i,t_i,s_i)$ satisfy $p(a_i)\ne0$.
\end{proposition}
\begin{proof}
Let $\widehat z_i=(a_i,\widehat t_i,\widehat s_i)$, $i=1,\ldots,\ell$, be the rational points constructed in \thref{cor:rational-basis}. We take $M$ to be the least common multiple of the positive denominators of the rational numbers $\widehat t_i,\widehat s_i$, written in lowest terms, and we let $z_i=(a_i,M\widehat t_i,M\widehat s_i)\in\Z^{k+2}$. Then
\[
 r_{M,p}(z_i)=M^2r_{1,p}(\widehat z_i)=0.
\]
More generally, the invertible map $(x,t,s)\mapsto D_M(x,t,s)=(x,Mt,Ms)$ maps $\Zeros(r_{1,p})$ onto $\Zeros(r_{M,p})$, since $r_{M,p}(D_Mz)=M^2r_{1,p}(z)$. For each monomial $x^\alpha t^\beta s^\gamma$ with $|\alpha|+\beta+\gamma\leq n$, its value at $D_Mz$ is given by $M^{\beta+\gamma}x^\alpha t^\beta s^\gamma$. Let $S_M$ be the diagonal $D_{k+2,n}\times D_{k+2,n}$ matrix whose diagonal entry indexed by $(\alpha,\beta,\gamma)$ equals $M^{\beta+\gamma}$. Then
\[
 \vct_{k+2,n}(D_Mz)=S_M\vct_{k+2,n}(z).
\]
Since $M>0$, the matrix $S_M$ is invertible and $V_{M,n}=S_M V_{1,n}$. By \thref{cor:rational-basis}, the vectors $\vct_{k+2,n}(\widehat z_i)$, $i=1,\ldots,\ell$, form a basis of $V_{1,n}$. Applying $S_M$ to this basis yields the vectors $S_M\vct_{k+2,n}(\widehat z_i)=\vct_{k+2,n}(z_i)$, which therefore form a basis of $V_{M,n}$. Since the first $k$ coordinates are unchanged by rescaling, $p(a_i)\ne0$ for every $i=1,\ldots,\ell$.
\end{proof}

\section{Proof of the main reduction theorem}
\label{sec:reduction}
To construct $m(p,n)$ in \eqref{eq:reduction-goal}, we take the average of the images under the moment map of the lattice points constructed in \thref{prop:span} and increase the moment associated with the monomial $t^n$, leaving all other moments unchanged. The following lemma provides the key argument for establishing the representability of the resulting vector.

\begin{lemma}[Positive perturbation of a basis representation]\thlabel{lem:compensation}
Let $v_1,\ldots,v_\ell$ be a basis of a finite-dimensional real vector space $V$, and set $m^0=\ell^{-1}\sum_{i=1}^{\ell}v_i$. If $(b_N)_{N\in\N}\subseteq V$ converges to $b\in V$ and $c>0$, then, for all sufficiently large $N$, we have
\begin{equation}\label{eq:absorb}
 m^0+cb=\sum_{i=1}^{\ell}\lambda_i^{(N)}v_i+cb_N,
 \qquad \lambda_i^{(N)}>0\quad (i=1,\ldots,\ell).
\end{equation}
In particular, if $v_1,\ldots,v_\ell$ and $b_N$ for all $N$ belong to a convex cone, then so does $m^0+cb$.
\end{lemma}
\begin{proof}
Let $B:\R^\ell\to V$ be the linear isomorphism defined by $B\lambda=\sum_{i=1}^{\ell}\lambda_i v_i$, and since $v_1,\ldots,v_\ell$ form a basis, $B^{-1}$ is well defined and continuous. With $\mathbf 1=(1,\ldots,1)\in\R^\ell$, we set
\[
 \lambda^{(N)}=\ell^{-1}\mathbf 1+cB^{-1}(b-b_N).
\]
Since $b_N\to b$ and $B^{-1}$ is continuous, $\lambda^{(N)}\to\ell^{-1}\mathbf 1$ and, thus, for sufficiently large $N$, all coordinates of $\lambda^{(N)}$ are strictly positive. Applying $B$ to this expression gives $B\lambda^{(N)}=m^0+c(b-b_N)$, which yields \eqref{eq:absorb}.
\end{proof}

We combine the boundedness criterion of \thref{prop:fibers} with the basis construction of \thref{prop:span} and the perturbation argument of \thref{lem:compensation}. The first will exclude representability when $p$ has no integer zero, while the latter two will yield an exact representing measure when such a zero exists.

\begin{theorem}[Effective construction of the prescribed moments]\thlabel{thm:construction}
Let $k\geq1$ and $p\in\Z[x_1,\ldots,x_k]\setminus\{0\}$.
For every integer $n\geq4\deg(p)+4$, there is a finite algorithm using rational arithmetic that constructs a vector $m(p,n)\in\Q^{D_{k+2,n}}$ satisfying
\begin{enumerate}[label=\textup{(\roman*)}]
    \item $m(p,n)_0=1$ and
          $m(p,n)\in\partial\Clo_{k+2,n}$;
    \item $\mathcal Z(p)\cap\Z^k\ne\emptyset$ if and only if
          $m(p,n)$ is $\Z^{k+2}-$representable.
\end{enumerate}
\end{theorem}
\begin{proof}
If $p$ is a nonzero constant, then $n\geq4$. Set $m(p,n)=\vct_{k+2,n}(0)+\et$. For $w_N=(0,\ldots,0,N,0)\in\Z^{k+2}$, we have
\[
 m(p,n)=\lim_{N\to\infty}\big((1-N^{-n})\vct_{k+2,n}(0)+N^{-n}\vct_{k+2,n}(w_N)\big).
\]
The vectors in the limit are represented by probability measures, so $m(p,n)\in\Clo_{k+2,n}$ and $m(p,n)_0=1$. Since $L_{m(p,n)}(t^2)=0$, it belongs to $\partial\Clo_{k+2,n}$ by \eqref{eq:face}. Any $\Z^{k+2}-$representing measure would be concentrated on $\{t=0\}$, contradicting $L_{m(p,n)}(t^n)=1$. This proves the claim for nonzero constant polynomials. Henceforth, let us assume $\deg(p)\geq1$, so that, in particular, $n\geq8$. Let $M$ and $\{z_1,\ldots,z_\ell\}$ be as in \thref{prop:span}, and set
\[
m^0=\frac1\ell\sum_{i=1}^\ell\vct_{k+2,n}(z_i).
\]
This is the moment vector of the probability measure $\mu^0=\ell^{-1}\sum_{i=1}^{\ell}\delta_{z_i}$. We define the vector $m(p,n)$ by
\begin{equation}\label{eq:output}
 m(p,n)=m^0+c\et,
\end{equation}
where $c=M^n+1-L_{m^0}(t^n)$.
By \thref{prop:span}, the integer $M$ and the lattice points
$z_1,\ldots,z_\ell$ are computable from $p$ and $n$.
Consequently, the rational vector $m(p,n)$ defined in
\eqref{eq:output} is computable from the inputs using
only exact rational arithmetic. Moreover, we have
\begin{equation}
\label{eq:unit-mass}
    m(p,n)_0=m^0_0=1,
\end{equation}
as $(\et)_0=0$. Each point $z_i=(a_i,t_i,s_i)$ satisfies $p(a_i)\ne0$ and $p(a_i)^2t_i^2+s_i^2=M^2.$
Since $p(a_i)$ is a nonzero integer, we have $|p(a_i)|\geq1$ and, hence, $|t_i|\leq M$. Therefore, for every integer $n\geq1$ we have
\[
 L_{m^0}(t^n)=\frac1\ell\sum_{i=1}^{\ell}t_i^n
 \leq\frac1\ell\sum_{i=1}^{\ell}|t_i|^n
 \leq M^n,
\]
and consequently $c=M^n+1-L_{m^0}(t^n)\geq1$. By the definition of $m(p,n)$, we obtain
\begin{equation}
\label{eq:identity}
    L_{m(p,n)}(t^n)=L_{m^0}(t^n)+c=M^n+1>M^n.
\end{equation}
Let us verify the remaining properties of $m(p,n)$ in three steps.

\medskip\noindent\textit{Step 1: $m(p,n)$ belongs to the boundary of $\Clo_{k+2,n}$.}
Independently of the existence of integer zeros of $p$, let us write $w_N=(0,\ldots,0,N,0)\in\Z^{k+2}$, so that, for every positive integer $N$ with $N^n\geq c$, the vector
\[
 m_N=\left(1-\frac{c}{N^n}\right)m^0+\frac{c}{N^n}\vct_{k+2,n}(w_N)
\]
is the moment vector of the probability measure $(1-c/N^n)\mu^0+(c/N^n)\delta_{w_N}$ on $\Z^{k+2}$. Since $N^{-n}\vct_{k+2,n}(w_N)\to\et$, we have $m_N\to m^0+c\et=m(p,n)$ and, thus, we have $m(p,n)\in\Clo_{k+2,n}$. Since $r_{M,p}$ vanishes on $\{z_1,\ldots,z_\ell\}$, we also have
\[
 L_{m^0}(r_{M,p}^2)=\frac1\ell\sum_{i=1}^{\ell}r_{M,p}(z_i)^2=0.
\]
Furthermore, $\deg(r_{M,p}^2)=4\deg(p)+4\leq n$, and so the Riesz functional of order $n$ is defined on $r_{M,p}^2$. Moreover, $r_{M,p}^2$ contains no powers of $t$ higher than four. Its coefficient of $t^n$ is therefore zero, i.e.\ $L_{\et}(r_{M,p}^2)=0$. Therefore, by linearity, we obtain
\begin{equation}\label{eq:active}
    L_{m(p,n)}(r_{M,p}^2)
    = L_{m^0}(r_{M,p}^2)+cL_{\et}(r_{M,p}^2)
    = 0.
\end{equation}
Finally, since $r_{M,p}^2\in\Pos_n(\Z^{k+2})\setminus\{0\}$, the identity \eqref{eq:active} implies, by \eqref{eq:face}, that $m(p,n)\in\partial\Clo_{k+2,n}$.

\medskip\noindent\textit{Step 2: an integer zero of $p$ yields an exact representation.}
Suppose that $p(x^*)=0$ for some $x^*\in\Z^k$. For each positive integer $N$, the point $ z_N^*=(x^*,N,M)$
belongs to $\Zeros(r_{M,p})\cap\Z^{k+2}$. By defining $b_N=N^{-n}\vct_{k+2,n}(z_N^*)$, we obtain the coordinatewise limit as $N\to\infty$
\begin{equation}\label{eq:asymptotic}
 b_N\longrightarrow\et.
\end{equation}
Indeed, for each index $(\alpha,\beta,\gamma)$ with $|\alpha|+\beta+\gamma\leq n$, the corresponding coordinate of $b_N$ is $(x^*)^\alpha M^\gamma N^{\beta-n}$, which tends to zero if $\beta<n$. If $\beta=n$, then necessarily $\alpha=0$ and $\gamma=0$, so this coordinate equals one.

To obtain an exact representation for $m(p,n)$, we now use the basis of $V_{M,n}$ constructed in \thref{prop:span}. Since $z_N^*\in\Zeros(r_{M,p})$, its image under the moment map
belongs to $V_{M,n}$. As $V_{M,n}$ is a linear subspace, we also
have $b_N=N^{-n}\vct_{k+2,n}(z_N^*)\in V_{M,n}$ for every $N$. Since $V_{M,n}$ is a finite-dimensional linear subspace and hence closed, \eqref{eq:asymptotic} implies that $\et\in V_{M,n}$ as well, and so $c(\et-b_N)$ belongs to $V_{M,n}$ and tends to zero. By applying \thref{lem:compensation} with $v_i=\vct_{k+2,n}(z_i)$ and $b=\et$, for every sufficiently large $N$ we get
\begin{equation}\label{eq:comp}
 m^0+c(\et-b_N)=\sum_{i=1}^{\ell}\lambda_i^{(N)}\vct_{k+2,n}(z_i),
 \qquad \lambda_i^{(N)}>0\quad (i=1,\ldots,\ell).
\end{equation}
By adding $cb_N$ to both sides of \eqref{eq:comp}, we obtain
\begin{equation}\label{eq:repr}
 m(p,n)=\sum_{i=1}^{\ell}\lambda_i^{(N)}\vct_{k+2,n}(z_i)
 +\frac{c}{N^n}\vct_{k+2,n}(z_N^*).
\end{equation}
By \eqref{eq:repr}, the finite non-negative measure $\mu=\sum_{i=1}^{\ell}\lambda_i^{(N)}\delta_{z_i}
 +cN^{-n}\delta_{z_N^*}$
is a $\Z^{k+2}-$representing measure for $m(p,n)$.

\medskip\noindent\textit{Step 3: a $\Z^{k+2}-$representing measure implies an integer zero of $p$.}
Suppose that $\mu$ is a $\Z^{k+2}-$representing measure for $m(p,n)$. By \eqref{eq:active} and \thref{rem:positivity}, $\mu$ is supported on $\Zeros(r_{M,p})\cap\Z^{k+2}$. If $p$ has no integer zero, then \thref{prop:fibers} gives $|t|\leq M$ at every point of the support. Thus, for every integer $n\geq1$ we have $t^n\leq|t|^n\leq M^n$ on the support of $\mu$. Since $\mu$ has unit mass, we obtain
\[
 \begin{aligned}
 L_{m(p,n)}(t^n)
 &=\int_{\Z^{k+2}}t^n\,\dd\mu\leq M^n\mu(\Z^{k+2})=M^n.
 \end{aligned}
\]
On the other hand, \eqref{eq:identity} gives $L_{m(p,n)}(t^n)>M^n$, which is a contradiction.

\end{proof}

The preceding construction achieves \eqref{eq:reduction-goal}
and ensures that $m(p,n)$ is rational, satisfies $m(p,n)_0=1$,
and belongs to $\partial\Clo_{k+2,n}$, regardless of whether $p$
has an integer zero. Thus, the reduction remains valid when
the truncated moment problem is restricted to rational vectors
on the boundary of the closed moment cone.

\begin{corollary}[Diophantine-to-moment reduction]\thlabel{thm:main}
For every $k\geq1$ we have
\[
 \DIOPH_k\leqm\BTMP_{k+2}(\Q)\leqm\TMP_{k+2}(\Q).
\]
Moreover, for every degree bound $D\in\Nzero$ and every integer $n\geq4D+4$, the restriction of $\DIOPH_k$ to polynomials of degree at most $D$ (including the zero polynomial) reduces to $\BTMP_{k+2}^{(n)}(\Q)$.
\end{corollary}
\begin{proof}
For each polynomial $p\in\Z[x_1,\ldots,x_k]$, we construct
a pair $(n,m(p,n))$ as follows:
\begin{itemize}
 \item If $p\ne0$, we set $n=4\deg(p)+4$ and construct
 $m(p,n)$ according to \thref{thm:construction}.
 \item If $p=0$, we set $n=2$ and
 $m(0,2)=\vct_{k+2,2}(0)$.
\end{itemize}
In the latter case, $m(0,2)$ is represented by $\delta_0$
and belongs to $\partial\Clo_{k+2,2}$ by \eqref{eq:face},
applied to $q(z)=\|z\|^2$. Thus, in both cases, the resulting vector satisfies
\[
 m(p,n)\in\Q^{D_{k+2,n}}\cap\partial\Clo_{k+2,n},
 \qquad m(p,n)_0=1,
\]
and
\[
 \Zeros(p)\cap\Z^k\ne\varnothing
 \quad\Longleftrightarrow\quad
 m(p,n)\in\Mom_{k+2,n}.
\]
Since the map $p\mapsto(n,m(p,n))$ is computable using only
integer and rational arithmetic, an algorithm deciding the
$\Z^{k+2}-$representability of $m(p,n)$ would also decide
whether $p$ admits an integer zero. This establishes the reduction $\DIOPH_k\leqm\BTMP_{k+2}(\Q).$

The second reduction follows immediately from
the definition of $\BTMP_{k+2}(\Q)$ as a
restriction of $\TMP_{k+2}(\Q)$.

Finally, if the degree of the input polynomials is bounded
by $D$ and the truncation order $n\geq4D+4$ is fixed,
we apply \thref{thm:construction} at this order for $p\ne0$
and set $m(0,n)=\vct_{k+2,n}(0)$ for $p=0$.
The same argument yields the fixed-order reduction.
\end{proof}

\section{Computational universality and decidable regimes}
\label{sec:undecidability}
We now combine \thref{thm:main} with Diophantine universality to encode every semidecidable decision problem as a rational moment problem. We then derive the undecidability consequences and identify decidable regimes for arbitrary real data.

\subsection{Universality, completeness and undecidability}
We first record that rational moment representability is recursively enumerable. This will give one direction of the completeness statement. For each integer $R\geq1$, let us write
\[
 K_R=[-R,R]^d\cap\Z^d.
\]
By Richter's theorem, in the form of \eqref{eq:atomic}, $m\in\Mom_{d,n}$ if and only if, for some integer $R\geq1$, the following linear feasibility problem is solvable:
\begin{equation}\label{eq:representability-grid}
 \exists (w_z)_{z\in K_R}:\qquad
 w_z\geq0\quad(z\in K_R),
 \qquad \sum_{z\in K_R}w_z\vct_{d,n}(z)=m.
\end{equation}
Indeed, each finite atomic representation is supported in some $K_R$, and conversely any feasible system gives a representing measure. At each fixed $R$, exact linear elimination decides feasibility using only field operations and comparisons. Testing $R=1,2,\ldots$, therefore, semidecides $\Mom_{d,n}$ for arbitrary real data, uniformly in $d$ and $n$. On rational inputs, the same search can be performed by a Turing machine using exact rational arithmetic, so the set of affirmative instances of $\TMP_d(\Q)$ is recursively enumerable for every $d\geq1$, including when the truncation order is part of the input.

\begin{theorem}[Computational universality]\thlabel{thm:exact-real}
There exists an integer $n_*\in\N$ such that, for every $d\geq13$, every fixed truncation order $n\geq n_*$ and every recursively enumerable set $A\subseteq\Nzero$, there is a total computable map
\[
 m_A:\Nzero\longrightarrow\Q^{D_{d,n}}
\]
satisfying, for every $a\in\Nzero$,
\begin{equation}\label{eq:universality}
 \begin{gathered}
 m_A(a)_0=1,\qquad m_A(a)\in\partial\Clo_{d,n},\\
 a\in A\quad\Longleftrightarrow\quad m_A(a)\in\Mom_{d,n}.
 \end{gathered}
\end{equation}
Consequently, both $\TMP_d^{(n)}(\Q)$ and $\TMP_d(\Q)$
are $\Sigma^0_1$-complete under computable many-one
reductions in the classical Turing model. In particular, $\BTMP_d^{(n)}(\Q)$ and $\TMP_d^{(n)}(\Q)$ are undecidable both in the classical Turing model and in the \hyperref[sec:model]{exact real arithmetic model} with rational program constants, and $\TMP_d^{(n)}$ is undecidable in the latter model.
\end{theorem}
\begin{proof}
By the Davis--Putnam--Robinson--Matiyasevich theorem \cite{dpr1961,mat1970} and the eleven-variable universal pair established by Bayer et al.~\cite[Theorem~A and Corollary~B]{bayeretal2025}, there exists an integer degree bound $D_*$, independent of $A$, such that every recursively enumerable set $A\subseteq\Nzero$ admits a polynomial $p_A\in\Z[u,x_1,\ldots,x_{11}]$ satisfying
\[
 a\in A\quad\Longleftrightarrow\quad
 \exists x\in\Z^{11}:p_A(a,x)=0,\qquad a\in\Nzero,
\]
with the degree of every nonzero specialization $p_A(a,\cdot)$ bounded by $D_*$. Let us set $n_*=4D_*+4$ and fix any $d\geq13$ and any integer $n\geq n_*$. For each input $a\in\Nzero$, let us define $p_a\in\Z[x_1,\ldots,x_{d-2}]$ by
\[
 p_a(x_1,\ldots,x_{d-2})=p_A(a,x_1,\ldots,x_{11}).
\]
Here $a$ is fixed, and the additional variables $x_{12},\ldots,x_{d-2}$, when $d>13$, do not occur in $p_a$. Thus, $p_a$ has an integer zero if and only if $a\in A$, and its degree is at most $D_*$ unless it is the zero polynomial. The fixed-order reduction in \thref{thm:main}, which also handles the zero polynomial, produces $m_A(a)=m(p_a,n)$. The map $a\mapsto m_A(a)$ is total and computable and satisfies all the properties in \eqref{eq:universality}. Since rational moment representability is recursively
enumerable by \eqref{eq:representability-grid}, this
proves the $\Sigma^0_1$-completeness of
$\TMP_d^{(n)}(\Q)$. The same conclusion holds for
$\TMP_d(\Q)$, since the truncation order can be
fixed at $n=n_*$. Taking $A$ to be an undecidable recursively enumerable set proves undecidability of the boundary restriction in the classical Turing model. By the simulation argument in Section~\ref{sec:prelim}, undecidability of $\BTMP_d^{(n)}(\Q)$ also holds in the exact real arithmetic model. Any decision algorithm for $\TMP_d^{(n)}$ would
also decide $\BTMP_d^{(n)}(\Q)$, which proves
the fixed-order consequences.
\end{proof}

\begin{corollary}[Explicit sufficient truncation order]\thlabel{cor:fixed}
The threshold $n_*$ in \thref{thm:exact-real} can be chosen as
\begin{equation}\label{eq:bound}
 n_*=8\cdot10^{63}+4.
\end{equation}
\end{corollary}
\begin{proof}
Applying the construction of Bayer et al.~\cite[Theorem~A and Corollary~B]{bayeretal2025}
to Jones's universal pair $(58,4)_{\Nzero}$~\cite{jones1982} yields a universal pair over $\Z$
with eleven unknowns and degree at most $1.69\cdot10^{63}$. We may therefore take $D_*=2\cdot10^{63}$ in the proof of \thref{thm:exact-real}, giving $n_*=4D_*+4=8\cdot10^{63}+4$.
\end{proof}

\begin{corollary}[Recursive isomorphism]
\thlabel{cor:equiv}
For every $d\geq13$, the problems $\DIOPH_d$ and
$\TMP_d(\Q)$ are recursively isomorphic. 
\end{corollary}
\begin{proof}
By the Davis--Putnam--Robinson--Matiyasevich theorem
\cite{dpr1961,mat1970} and the eleven-variable
universal pair of Bayer et al.~
\cite[Theorem~A and Corollary~B]{bayeretal2025},
$\DIOPH_d$ is $\Sigma^0_1$-complete for every
$d\geq11$. Since $\TMP_d(\Q)$ is also
$\Sigma^0_1$-complete for every $d\geq13$
by \thref{thm:exact-real}, the two problems are
many-one equivalent. Myhill's theorem
\cite{myhill1955} yields the stronger conclusion
that they are recursively isomorphic.
\end{proof}

\subsection{Comparison with decidable settings}
\begin{proposition}[Decidability on $\Z$]\thlabel{prop:univariate}
In the \hyperref[sec:model]{exact real arithmetic model}, the truncated $\Z-$moment problem is decidable for arbitrary real input vectors, uniformly in the truncation order.
\end{proposition}
\begin{proof}
We use the decision procedure \textsc{DecideZ}
introduced in \cite[Section~6.2]{io2026}, which relies on the
subroutine \textsc{MinZ} described in \cite[Section~6.1]{io2026}.
Let $m\in\R^{n+1}$ be a given vector. If $m_0<0$, then
$m$ is not $\Z-$representable, whereas if $m_0=0$, it is
$\Z-$representable if and only if $m=0$. Hence, we may assume
without loss of generality that $m_0>0$ and, by normalizing
$m$ by its zeroth component, reduce to the case $m_0=1$.

Each call of \textsc{MinZ} takes an interior, normalized moment vector of order $2r-1$, for some $r\geq1$. For $r>1$, the extremal Hamburger completion has supporting nodes given by the roots of a monic polynomial $q_r$ of degree $r$, whose coefficients are obtained by solving the linear system in \cite[Proposition~5.9 and equation~(7)]{io2026}. The subroutine needs only the integer roots of $q_r$ and the floors of its noninteger roots. Writing $q_r(T)=T^r+\sum_{j=0}^{r-1}b_jT^j$, the Cauchy root bound (see e.g. \cite[Lemma~10.2]{bpr}) ensures that every real root $\xi$ satisfies
\[
 |\xi|\leq1+\sum_{j=0}^{r-1}|b_j|.
\]
By increasing an integer $B$ until it exceeds this bound, we obtain an interval $[-B,B]$ containing all real roots. Evaluating $q_r$ at the integers in this interval identifies its integer roots, while Sturm's theorem \cite{bpr} counts the distinct real roots in each open interval $(j,j+1)$, $j\in\Z$; every such root has floor $j$. For $r=1$, the integer part of the first moment is obtained directly by finite integer search. Once the integer supporting nodes are known, the weights are recovered by solving a Vandermonde system over $\R$.

All these steps, as well as the remaining operations of \textsc{MinZ} and \textsc{DecideZ}, use only exact field operations and comparisons. Their correctness and termination, established in \cite[Section~6]{io2026}, therefore give the desired decision algorithm.
\end{proof}

\begin{remark}[The semialgebraic counterpart]\thlabel{rem:real}
Let $K\subseteq\R^d$ be a semialgebraic set described by a finite Boolean combination of polynomial equalities and inequalities with real coefficients. If the description of $K$, including these coefficients, is provided as exact input data, then the truncated moment problem on $K$ is decidable for arbitrary real input vectors in our exact real arithmetic model. The zero vector is represented by the zero measure. By Richter's theorem, for $m\ne0$ the existence of a $K$-representing measure is equivalent to the existential formula
\[
 \exists z_1,\ldots,z_D\in K,\quad \exists w_1,\ldots,w_D\geq0:\quad
 \sum_{i=1}^{D}w_i z_i^\alpha=m_\alpha
 \quad (|\alpha|\leq n),
\]
where $D=D_{d,n}$ (unused atoms may be assigned zero weights). The Tarski--Seidenberg quantifier elimination theorem for real closed fields \cite{bpr} allows us to eliminate the existential quantifiers over the support points $z_i$ and the weights $w_i$ algorithmically. Treating the prescribed moments and the coefficients defining $K$ as free variables, we obtain an equivalent finite Boolean combination of polynomial equalities and inequalities with rational coefficients involving only these parameters. Thus, deciding whether a $K$-representing measure exists reduces to evaluating these polynomials at the given real inputs and checking their signs, using only exact arithmetic and comparisons. This procedure is uniform in the finite description of $K$ and in the truncation order. For $K=\Z^d$, Richter's theorem still provides a finite atomic representation, but the integrality constraints on the support points are not semialgebraic.
\end{remark}

The search in \eqref{eq:representability-grid} recognizes all $\Z^d-$representable vectors, including those on the boundary of $\Clo_{d,n}$. We now show how to recognize every point outside $\Clo_{d,n}$.

\begin{proposition}[Semidecidability of the exterior]
\thlabel{prop:exterior-decidability}
In the \hyperref[sec:model]{exact real arithmetic model}, for every $d,n\geq1$ the set $\R^{D_{d,n}}\setminus\Clo_{d,n}$ is semidecidable. More precisely, $m\notin\Clo_{d,n}$ if and only if, for some integer $R\geq1$, there exists $q\in\Poly_{d,n}$ satisfying the following first-order condition, whose feasibility is decidable for each fixed $R$:
\begin{equation}\label{eq:off-boundary-outer-test}
 \begin{aligned}
  L_m(q)&<0,\\
  q(z)&\geq0 &&(z\in K_R),\\
  \forall x\in\R^d:\quad
  \|x\|^2\geq R^2&\ \Longrightarrow\ q(x)\geq0.
 \end{aligned}
\end{equation}
\end{proposition}
\begin{proof}
We first verify that the test certifies non-representability and that its feasibility is decidable. Every lattice point either belongs to $K_R$ or has Euclidean norm greater than $R$. Hence, any polynomial satisfying \eqref{eq:off-boundary-outer-test} belongs to $\Pos_n(\Z^d)$ and, since $L_m(q)<0$, certifies that $m\notin\Clo_{d,n}$ by \thref{rem:positivity}. By writing
\[
 q(X)=\sum_{\alpha\in\mathcal I_{d,n}}c_\alpha X^\alpha,
\]
we see that for fixed $d,n,R$ the condition \eqref{eq:off-boundary-outer-test} is a first-order formula with rational coefficients: the $c_\alpha$ are existentially quantified, the variables $x_i$ universally quantified, and the moments $m_\alpha$ free. Effective quantifier elimination over real closed fields \cite{bpr} yields an equivalent finite Boolean combination of polynomial sign conditions in $m$ with rational coefficients. Evaluating these polynomials at the given exact real input and checking their signs decides the condition using only field operations and comparisons.

Now let $m\notin\Clo_{d,n}$. By \thref{rem:positivity}, there exists $p\in\Pos_n(\Z^d)$ such that $L_m(p)<0$, whose leading homogeneous component $p_{\mathrm{hom}}$ satisfies
\[
 p_{\mathrm{hom}}(a)=\lim_{k\to\infty}k^{-\deg(p)}p(ka)\geq0,
 \qquad a\in\Z^d.
\]
For every $x\in\Q^d$, let us choose a positive integer $N$ such that $Nx\in\Z^d$. By homogeneity, we have
\[
 p_{\mathrm{hom}}(x)=N^{-\deg(p)}p_{\mathrm{hom}}(Nx)\geq0,
\]
and by continuity and density of $\Q^d$ in $\R^d$, it follows that $p_{\mathrm{hom}}\geq0$ on $\R^d$. In particular, $\deg(p)$ is even, since otherwise $p_{\mathrm{hom}}$ would change sign. Let us write $\deg(p)=2r\leq n$. For sufficiently small $\varepsilon>0$, the polynomial
\begin{equation}\label{eq:off-boundary-perturbation}
 q_\varepsilon(X)=p(X)+\varepsilon(1+\|X\|^2)^r
\end{equation}
still satisfies $L_m(q_\varepsilon)<0$, while
\[
 q_\varepsilon(z)\geq\varepsilon(1+\|z\|^2)^r>0
 \qquad(\forall z\in\Z^d).
\]
For $r\geq1$, its homogeneous component of degree $2r$ satisfies
\[
 (q_\varepsilon)_{2r}(x)
 =p_{\mathrm{hom}}(x)+\varepsilon\|x\|^{2r}
 \geq\varepsilon\|x\|^{2r},
\]
and the lower-degree terms are bounded in absolute value by $A\|x\|^{2r-1}$ for $\|x\|\geq1$, for some $A\geq0$. Consequently, we have
\[
 q_\varepsilon(x)\geq
 \varepsilon\|x\|^{2r}-A\|x\|^{2r-1}>0
 \quad\text{whenever }\|x\|>\max\{1,A/\varepsilon\}.
\]
For $r=0$, $q_\varepsilon$ is a positive constant. In both cases, $q_\varepsilon$ satisfies \eqref{eq:off-boundary-outer-test} for every sufficiently large integer $R$. Testing $R=1,2,\ldots$, therefore, recognizes every exterior point and no other point, uniformly in $d$ and $n$.
\end{proof}

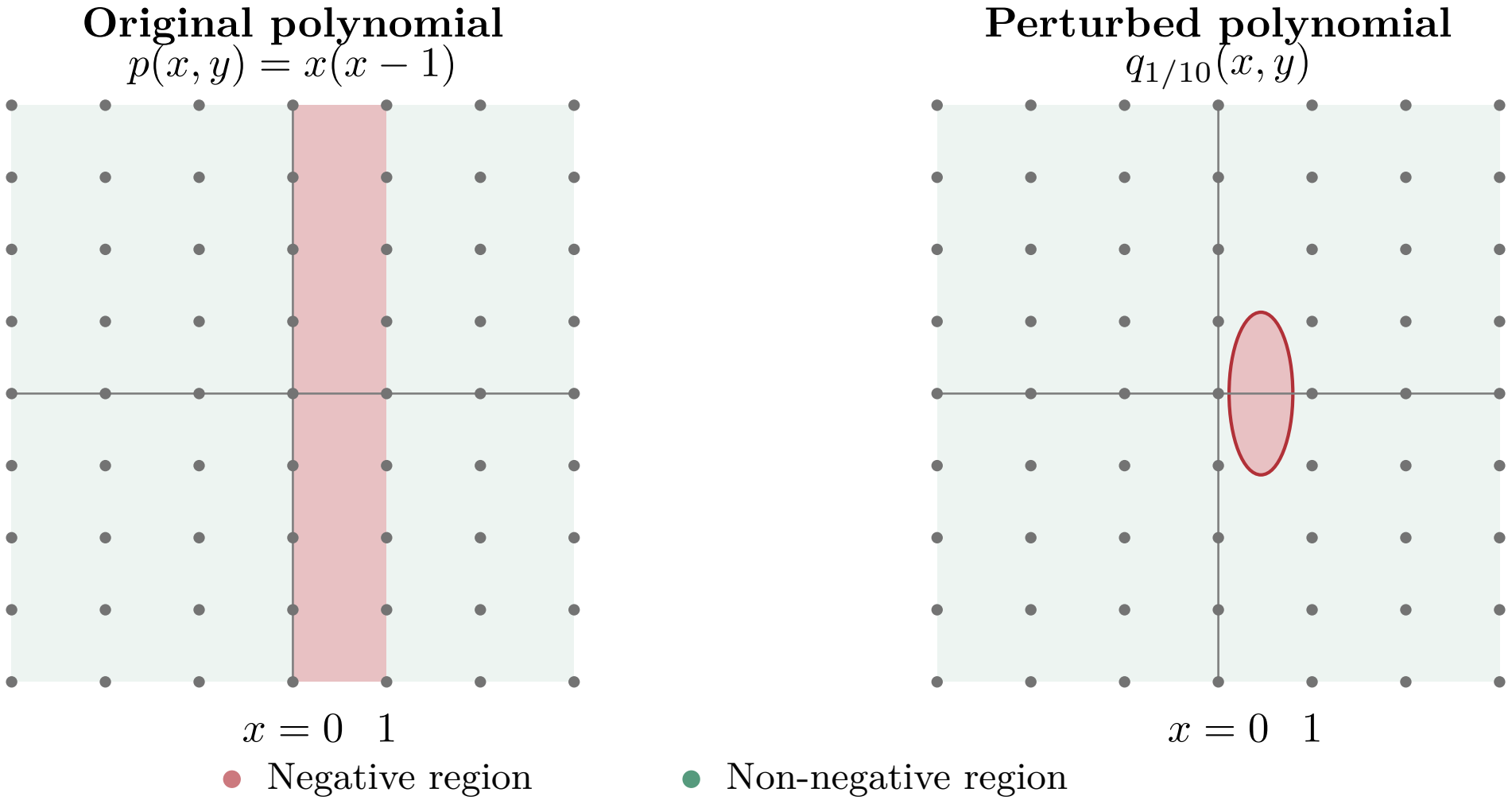
\begin{figure}[htbp]
\centering
\begin{tikzpicture}[x=0.78cm,y=0.60cm,font=\small, scale = 1]
 \definecolor{latticegreen}{RGB}{29,121,82}
 \definecolor{latticered}{RGB}{177,49,56}
 \foreach \shift/\title/\formula in {
    0/Original polynomial/{p(x,y)=x(x-1)},
    7.7/Perturbed polynomial/{q_{1/10}(x,y)}} {
  \begin{scope}[xshift=\shift cm]
   \node[font=\small\bfseries] at (0,5.1) {\title};
   \node at (0,4.55) {$\formula$};
   \fill[latticegreen!8] (-3,-4) rectangle (3,4);
   \ifdim\shift pt=0pt
    \fill[latticered!30] (0,-4) rectangle (1,4);
   \else
    \filldraw[fill=latticered!30,draw=latticered,line width=0.8pt]
     ({5/11},0) ellipse [x radius={sqrt(14)/11},y radius={sqrt(14/11)}];
   \fi
   \draw[black!50,line width=0.5pt] (-3,0)--(3,0);
   \draw[black!50,line width=0.5pt] (0,-4)--(0,4);
   \foreach \i in {-3,...,3}
    \foreach \j in {-4,...,4}
     \fill[black!55] (\i,\j) circle [radius=1.35pt];
   \node[below=4pt] at (0,-4) {$x=0$};
   \node[below=4pt] at (1,-4) {$1$};
  \end{scope}
 }
 \fill[latticered!65] (-0.65,-5.35) circle [radius=2.1pt];
 \node[anchor=west,font=\footnotesize] at (-0.45,-5.35) {Negative region};
 \fill[latticegreen!75] (4.25,-5.35) circle [radius=2.1pt];
 \node[anchor=west,font=\footnotesize] at (4.45,-5.35) {Non-negative region};
\end{tikzpicture}
\caption{The polynomial $p(x,y)=x(x-1)$ is non-negative on $\Z^2$ but negative throughout the unbounded strip $0<x<1$. For $\varepsilon=1/10$, the perturbation $q_\varepsilon(x,y)=p(x,y)+\varepsilon(1+x^2+y^2)$ remains positive on $\Z^2$, while the region where it is negative is a bounded ellipse.}
\label{fig:off-boundary-perturbation}
\end{figure}

\begin{example}[Making negativity occur only in a bounded region]
\thlabel{ex:off-boundary-perturbation}
The polynomial $p(x,y)=x(x-1)$ is non-negative on $\Z^2$, but it is negative throughout the unbounded strip $0<x<1$. For any $\varepsilon>0$, let us consider
\[
 q_\varepsilon(x,y)=x(x-1)+\varepsilon(1+x^2+y^2).
\]
This polynomial is strictly positive on $\Z^2$ and satisfies $q_\varepsilon(x,y)\geq-\frac14+\varepsilon(1+x^2+y^2)$. Thus, its negative region is bounded. If $L_m(p)<0$, choosing $\varepsilon$ sufficiently small also preserves $L_m(q_\varepsilon)<0$. For the value $\varepsilon=1/10$ illustrated in Figure~\ref{fig:off-boundary-perturbation}, completing the square gives
\[
 q_{1/10}(x,y)
 =\frac{11}{10}\left(x-\frac5{11}\right)^2
  +\frac1{10}y^2-\frac7{55}.
\]
The region where $q_{1/10}$ is negative is, therefore, the ellipse
\[
 \frac{(x-5/11)^2}{14/121}+\frac{y^2}{14/11}<1,
\]
which contains no lattice point.
\end{example}

\begin{theorem}[A partial decision algorithm for representability]
\thlabel{thm:off-boundary}
In the \hyperref[sec:model]{exact real arithmetic model}, there is an algorithm which, given integers $d,n\geq1$ and an arbitrary real vector $m\in\R^{D_{d,n}}$ satisfying
\[
 m\notin\Clo_{d,n}\setminus\Mom_{d,n},
\]
terminates after finitely many steps and determines which of the following alternatives holds:
\[
 m\in\Mom_{d,n},
 \qquad\text{or}\qquad
 m\notin\Clo_{d,n}.
\]
On inputs in $\Clo_{d,n}\setminus\Mom_{d,n}$, the algorithm does not terminate. Consequently, under the stated promise, the $n-$truncated $\Z^d-$moment problem is decidable for arbitrary real input vectors, uniformly in $d$ and $n$.
\end{theorem}
\begin{proof}
We initialize $R=1$ and repeat the following finite steps:
\begin{enumerate}[label=\textup{(\arabic*)}]
 \item Perform the linear feasibility test \eqref{eq:representability-grid}. If it succeeds, return \textsc{Yes}: $m\in\Mom_{d,n}$.
 \item Otherwise, perform the exterior test \eqref{eq:off-boundary-outer-test}. If it succeeds, return \textsc{No}: $m\notin\Clo_{d,n}$.
 \item If neither test succeeds, replace $R$ by $R+1$ and repeat.
\end{enumerate}
Each test terminates for fixed $R$. By \eqref{eq:representability-grid}, the first test succeeds for some $R$ if and only if $m\in\Mom_{d,n}$. By \thref{prop:exterior-decidability}, the second succeeds for some $R$ if and only if $m\notin\Clo_{d,n}$. Thus, the algorithm fails to terminate precisely when $m\in\Clo_{d,n}\setminus\Mom_{d,n}$.
\end{proof}

Since $\Mom_{d,n}$ is convex and full dimensional by \thref{rem:dimension}, $\Int\Mom_{d,n}=\Int\Clo_{d,n}$. Thus $\Clo_{d,n}\setminus\Mom_{d,n}$ consists precisely of the non-representable boundary points. For $d\geq13$ and $n\geq n_*$, this set is not semidecidable in either computational model, even on rational inputs of unit mass. Otherwise, running such a semidecision procedure in parallel with the search in \eqref{eq:representability-grid} would decide $\BTMP_d^{(n)}(\Q)$, contradicting \thref{thm:exact-real}.

\begin{remark}[Recent refinements of the arithmetic input]\thlabel{rem:new}
The principal dimension bound $13$ and the sufficient truncation threshold in \thref{cor:fixed} rely on
Jones's universal pair $(58,4)_{\Nzero}$ and the construction of Bayer et al.~\cite[Theorem~A]{bayeretal2025}, formally verified by Bayer and David~\cite{bayer2025}.
Although a smaller degree bound can be obtained from the pair $(32,12)_{\Nzero}$, we use the former
since, as pointed out in~\cite{bayeretal2025}, Jones does not provide a proof of the latter. The November 27, 2026 version of Sun's preprint \cite[Theorem~1.1 and Corollary~1.3]{sun2026} claims a nine-variable integer universality theorem with an explicit degree bound $D_{\mathrm{Sun}}=200192\cdot5^{47}+44296$. Conditional on this result, the same proofs give $d\geq11$ and, for the fixed-order statements, any integer $n\geq4D_{\mathrm{Sun}}+4$. A further preprint by Sun and Xie, posted on 6 December 2026 \cite{sunxie2026}, announces integer universality with five unknowns. If confirmed, applying \thref{thm:main} to a polynomial representing a single recursively enumerable complete set would yield universality for $d\geq7$ at every sufficiently large fixed truncation order, without specifying an explicit order threshold.
\end{remark}

\section*{Declaration of AI assistance}
During the preparation of this work, the authors used OpenAI GPT-6.2 Sol and GPT-6.3
Astra to improve the clarity and the
readability of the manuscript. After using these tools, the authors reviewed and edited the
content as needed and take full responsibility for the content of the published article.
\bibliographystyle{plain}
\bibliography{references}
\end{document}